\documentclass[12pt]{article}

\usepackage{amsfonts}
\usepackage{amssymb}
\usepackage{amsthm}
\usepackage{amsmath}
\usepackage{mathrsfs}
\usepackage{xcolor}
\usepackage[all]{xy}
\usepackage[utf8]{inputenc}

\def\uno{\mathbf{1}}
\def\mpn{\medskip\par\noindent}

\usepackage[left=1.20in,right=1.20in]{geometry}
\newcommand{\Ind}{\mathrm{Ind}}
\newcommand{\Res}{\mathrm{Res}}
\newcommand{\Def}{\mathrm{Def}}
\newcommand{\Inf}{\mathrm{Inf}}
\newcommand{\Iso}{\mathrm{Iso}}

\newcommand{\Ker}{\mathrm{Ker}}

\newcommand{\oviz}[1]{\overleftarrow{#1}}
\newcommand{\ovder}[1]{\overrightarrow{#1}}

\theoremstyle{plain}
\newtheorem{teo}{Theorem}[section]
\newtheorem*{teo-non}{Theorem}
\newtheorem{prop}[teo]{Proposition}
\newtheorem{coro}[teo]{Corollary}
\newtheorem{lema}[teo]{Lemma}

\theoremstyle{definition}
\newtheorem{defi}[teo]{Definition}
\newtheorem{nota}[teo]{Notation}

\theoremstyle{remark}

\newtheorem{rem}[teo]{Remark}
\def\CA{\mathcal{A}}
\def\CB{\mathcal{B}}
\def\CC{\mathcal{C}}

\def\CX{\mathcal{X}}
\def\CU{\mathcal{U}}

\def\CF{\mathcal{F}}

\def\CP{\mathcal{P}}

\def\CS{\mathcal{S}}
\def\CT{\mathcal{T}}

\def\Q{\mathbb{Q}}
\def\Z{\mathbb{Z}}
\def\un{\mathbf{1}}

\def\normal{\trianglelefteq}

\definecolor{macouleur}{rgb}{.5,0,1}
\def\mpn{\medskip\par\noindent}

\def\endpf{~\leaders\hbox to 1em{\hss\  \hss}\hfill~\raisebox{.5ex}{\framebox[1ex]{}}\smallskip\par}
\reversemarginpar

\def\sur{\overline}
\def\Bgr{B\text{-}\mathrm{gr}}

\author{{ Serge Bouc, J. Miguel Calder\'on and Nadia Romero}}

\title{The prime ideals of the Burnside biset functor in characteristic zero}

\date{ }

\begin{document}
\maketitle
\begin{abstract}
We introduce the notion of {\em prime ideal} in a commutative Green biset functor over a commutative unital ring, and give a characterization of these ideals, very similar to the definition of prime ideals in a commutative ring. This leads to the notion of {\em integral} commutative Green biset functor. \par
Next we focus on the case of the Burnside Green biset functor $kB$ over a field~$k$ of characteristic 0. We describe the poset of prime ideals of $kB$ in terms of {\em upper directed lower closed} subsets of the poset $[\Bgr]$ of isomorphism classes of finite $B$-groups. We characterize these upper directed lower closed subsets in terms of {\em saturating subgroups} of direct products. We also show that $kB$ is an integral Green biset functor. Finally, we introduce the {\em Zariski topology} on the prime spectrum $\operatorname{Spec}(kB)$, and show that it is irreducible.\smallskip\par
\end{abstract}

\section{Introduction}

Let $R$ be a commutative ring with identity element. The direct product of finite groups endows the biset category $R\CC$ over $R$ (see Chapter 3 of \cite{biset}) with a symmetric monoidal category. By Day convolution, this gives a symmetric monoidal structure on the category $\CF_R$ of biset functors over $R$: Two biset functors $M$ and $N$ over $R$ admit a tensor product $M\otimes N$ in $\CF_R$ (see Chapter 8 of \cite{biset}). This tensor product is commutative and associative (up to isomorphism), and admits an identity element, namely the Burnside functor $RB$ over $R$.\par
A Green biset functor (over $R$) is then defined (see Section~8.5 of~\cite{biset}) as a monoid in the monoidal category $\CF_R$. Equivalently, a Green biset functor over $R$ is a biset functor $A$ over $R$ endowed with a bilinear product
$$(\alpha,\beta)\in A(G)\times A(H)\mapsto \alpha\times\beta\in  A(G\times H),$$
for every pair $(G,H)$ of finite groups, which is bifunctorial, associative, and possesses an identity element $\varepsilon_A\in A(\un)$. So, loosely speaking, a Green biset functor is a ring, ``thickened'' at every finite group.\par
It is then natural to try to generalize to Green biset functors properties and structures that are considered in classical ring theory. This has been achieved for some of them in recent years (\cite{centros}, \cite{greenfields}, \cite{koszul-monoidal}, \cite{romero-simple}, \cite{romero-hochschild}, \cite{shifted}, \cite{calderon-ideals}, \cite{coskun-muslumov}, \cite{garcia-support},\ldots). The present paper deals with the notion of {\em prime ideal} in a commutative Green biset functor, and focuses on the Burnside functor $kB$ over a field $k$ of characteristic 0. \par
After recalling, in Section~2, the description of the lattice of ideals of $kB$ in terms of $B$-groups (see~Section~7.3.4 of~\cite{doublact} or Theorem 5.4.14 of~\cite{biset}), we define, in Section \ref{general definitions}, prime ideals in a commutative Green biset functor. We state a characterization of these ideals (Proposition~\ref{equiv-prime}), very similar to the definition of prime ideals in commutative rings.

 In Section~\ref{primes in kB} we give a characterization (Proposition~\ref{prime directed}) of prime ideals in $kB$ in terms of {\em upper directed lower closed subsets} of the poset $[\Bgr]$ of isomorphism classes of finite $B$-groups. This leads to the description (Theorem 4.8) of the poset of prime ideals of $kB$ as the opposite poset of upper directed lower closed subsets of $[\Bgr]$. In Section~\ref{saturating}, we characterize (Corollary 5.5) upper directed lower closed subsets of $[\Bgr]$ in terms of {\em saturating subgroups} of direct products. Also, we show that $kB$ is {\em integral} as a Green biset functor (that is, the zero ideal of $kB$ is prime), and give some examples. 

Finally, in Section~\ref{zariski}, we introduce the {\em Zariski topology} on the prime spectrum $\operatorname{Spec}(kB)$ of $kB$, and show (Theorem~\ref{irreducible}) that it is irreducible.

\section{Preliminaries}

If $R$ is a commutative ring with identity element, the biset category over $R$ is denoted by $R\CC$.

\begin{defi}
For a finite group $G$, we define the $(\uno, G\times G)$-biset,
\begin{displaymath}
\oviz{G}=\Def_{\uno}^{\Delta (G)}\circ \Res_{\Delta (G)}^{G\times G}
\end{displaymath}
and the $(G\times G, \uno)$-biset
\begin{displaymath}
\ovder{G}=\Ind_{\Delta (G)}^{G\times G}\circ\Inf_{\uno}^{\Delta (G)}.
\end{displaymath}
\end{defi}

The following proposition appeared first in Section 8.6 of \cite{biset}.

\begin{prop}[Proposition 2.11 in \cite{romero-simple}]
 Let $A$ be a Green biset functor over $R\CC$ and $\CP_A$ be the following category. The objects of $\CP_A$ are those of $R\CC$ and for $G$ and $H$ finite groups, $Hom_{\CP_A}(H,\, G)=A(G\times H)$. If $K$ is another finite group, the composition of $\beta\in A(H\times G)$ and $\alpha\in A(G\times K)$ in $\CP_A$ is the following:
\begin{displaymath}
\beta \circ \alpha = A(H\times \oviz{G}\times K)(\beta\times\alpha).
\end{displaymath}
The identity morphism of $G$ in $\CP_A$ is $A(\ovder{G})(\varepsilon_A)$. Then $\CP_A$ is an $R$-linear category and $A$-Mod is equivalent to the category of  $R$-linear functors from $\CP_A$ to $R$-Mod.
\end{prop}

From this equivalence we have the following standard result, which will be used in Section~\ref{general definitions}.

\begin{lema}
\label{sub-gen}
Let $A$ be a Green biset functor, $M$ an $A$-module and $\mathcal{G}$ be a set of finite groups. For each $G\in \mathcal{G}$, let $\Gamma_G$ be a subset of $M(G)$. Then, if $K$ is a finite group  and $N$ is the $A$-submodule of $M$ generated by the sets $\Gamma_G$, with $G$ running in $\mathcal{G}$, we have
\begin{displaymath}
N(K)=\sum_{G\in \mathcal{G}}\sum_{\gamma_G\in\Gamma_G} M(\mathrm{Hom}_{\mathcal{P}_A}(G,\, K))(\gamma_G).
\end{displaymath}
\end{lema}

\subsection{Ideals of $kB$}

In what follows $k$ is a field of characteristic $0$.

\begin{teo}[2.5.1 and 2.5.2 in \cite{biset}]
    The Burnside algebra $kB(G)$ is a split semisimple commutative $k$-algebra. More precisely,
\[
kB(G)\cong \prod_{H\in [S_G]} k,
\]
where $[S_G]$ is a set of representatives of the conjugacy classes of subgroups of $G$. Under this isomorphism, the primitive idempotent $e_H^G$ corresponds to the identity element of the factor indexed by $H$.
\end{teo}

\begin{defi}
Let $N\unlhd G$. The  rational number $m_{G,N}$ (Notation 5.2.2 in \cite{biset}) is defined by
$$m_{G,N}=\frac{1}{|G|}\sum_{\substack{X\leq G\\XN=G}}|X|\mu(X,G),$$
where $\mu$ is the M\"obius function of the poset of subgroups of $G$, ordered by inclusion.
\end{defi}
Viewing $m_{G,N}\in\Q$ as an element of $k$ via the inclusion $\Q\subseteq k$, the following equality (Theorem 5.2.4 in \cite{biset})
\[
\Def_{G/N}^{\,G}(e_G^G)
=
m_{G,N}\,e_{G/N}^{\,G/N}
\]
holds in $kB(G)$.

\begin{defi}
A finite group $G$ is called a \emph{$B$-group} if for every nontrivial normal subgroup $N$ of $G$, the constant
$m_{G,N}$ is zero, or equivalently,
\[
\Def_{G/N}^{G}e_G^G=0
\quad\text{in }kB(G/N).
\]
The class of all $B$-groups is denoted by $B\text{-}\mathrm{gr}$.
\end{defi}

\begin{defi} For finite groups $G$ and $H$, we say that $H$ is a {\em quotient} of $G$ (notation $G\gg H$) if there exists a surjective group homomorphism from $G$ to $H$. We also write $H\ll G$ for $G\gg H$.\par
Let $[B\text{-}\mathrm{gr}]$ be a set of representatives of the isomorphism classes of
$B$-groups. For a $B$-group $G$, denote by $[G]$ its representative in $[\Bgr]$. The relation $\gg$ on finite groups induces a partial order on $[\Bgr]$, still denoted by $\gg$. 

A subset $\CA$ of $[\Bgr]$ is called {\em (upper) closed} if
\[
H\in \CA \text{ and } G\gg H
\quad\Longrightarrow\quad
G\in \CA.
\]
A subset $\CS$ of $[\Bgr]$ is called {\em (upper) directed} if any pair of elements of $\CS$ admits an upper bound in $\CS$: If $G,H\in \CS$, then there exists $K\in \CS$ with $K\gg G$ and $K\gg H$. 
\end{defi}
Unless otherwise specified, by a {\em closed subset} of $[\Bgr]$, we mean an {\em upper} closed subset.

\begin{teo}[Theorem 5.4.14. in \cite{biset}]\label{closed correspondence}
Let $\mathcal{S}_{k\mathcal{C}}$ denote the set of subfunctors of the Burnside
functor $kB$ on $k\mathcal{C}$, ordered by inclusion, and let
$\mathcal{T}_{k\mathcal{C}}$ denote the set of upper closed subsets of
$[B\text{-}\mathrm{gr}]$, ordered by inclusion. For $H\in B\text{-}\mathrm{gr}$, let $\mathbf{e}_H$ denote the subfunctor of $kB$ generated by $e_H^H\in kB(H)$.

Then the map
\[
\Theta:F\longmapsto
\{\,H\in[B\text{-}\mathrm{gr}_k]\mid \mathbf{e}_H\subseteq F\,\}
\]
is an isomorphism of lattices.

Its inverse is the map
\[
\Psi:\CA\longmapsto
\sum_{H\in \CA}\mathbf{e}_H.
\]
\end{teo}

\section{General definitions}\label{general definitions}

In what follows $R$ is a commutative ring with identity element and $A$ is a commutative Green biset functor  over $R$. 

\begin{defi}
Let $I$ and $J$ be ideals of $A$. The product of $I$ and $J$, denoted simply as $IJ$, is the image of the product of $A$ restricted to $I$ and $J$, that is, the image of the arrow
\begin{displaymath}
\mu_A|_{I\otimes J}:I\otimes J\rightarrow A.
\end{displaymath}
\end{defi}

\begin{rem}
\label{desc-prod}
By the paragraph following Remark 2.5 in \cite{separability}, we can describe the product $IJ$ in the following way. Let $K$ be a finite group. An element in $(I\otimes J)(K)$ is a sum of elements of the form $[m\otimes n]_{D,D',f}$, where $D$ and $D'$ belong to  $\mathcal{S}$, a set of representatives of the isomorphism classes of finite groups, $f:D\times D'\rightarrow K$ is  an arrow in $R\mathcal{C}$, $m\in I(D)$ and $n\in J(D')$. This element maps to $A(f)(m\times n)$ under $\mu_A$. Hence, any element in $IJ(K)$ is a sum of elements of this form.
\end{rem}

\begin{lema}
Let $A$, $I$ and $J$ be as in the previous definition. Then $IJ$ is an ideal of~$A$.
\end{lema}
\begin{proof}
By definition, $IJ$ is a subfunctor of $A$. To see it is an $A$-submodule, let $L$ and $K$ be finite groups and $a\in A(L)$.  By the previous remark, we can consider an element of the form $A(f)(m\times n)\in IJ(K)$, with $m\in I(D)$, $n\in J(D')$ and $f:D\times D'\rightarrow K$ in $R\mathcal{C}$. Then,
\begin{displaymath}
a\times A(f)(m\times n)=A(L\times f)(a\times (m\times n))=A(L\times f)((a\times m)\times n),
\end{displaymath}
which is the image of $[(a\times m)\otimes n]_{LD,D',Lf}\in (I\otimes J)(L\times K)$ (if necessary, the $L$ in the subscript can be replace by an isomorphic group, and the corresponding isomorphism added).
\end{proof}

\begin{lema}
\label{gen-prod}
Let $I$ and $J$ be ideals of $A$ and $\mathcal{S}$ be a set of representatives of the isomorphism classes of finite groups. For $(D, D')\in \mathcal{S}\times \mathcal{S}$, consider the set
\begin{displaymath}
\Gamma_{D,D'}=\{m\times n\mid m\in I(D),n\in J(D') \}\subset A(D\times D').
\end{displaymath}
Then $IJ$ is the ideal of $A$ generated by the sets $\Gamma_{D,D'}$ with $(D, D')$ running in $\mathcal{S}\times \mathcal{S}$. 
\end{lema}
\begin{proof}
Let $T$ be the ideal generated by the $\Gamma_{D,D'}$. By Remark \ref{desc-prod}, $\Gamma_{D,D'}\subseteq IJ(D\times D')$ for all $(D, D')\in \mathcal{S}\times \mathcal{S}$, so $T\leq IJ$. Let us see that $IJ(K)\subseteq T(K)$, for any finite group $K$. Using again Remark \ref{desc-prod}, we can consider an element of the form $A(f)(m\times n)$ in $IJ(K)$. Since $m\times n\in T(D\times D')$ and $T$ is a functor, we have that 
$T(K)\ni T(f)(m\times n)$, but this is equal to $A(f)(m\times n)$. So $IJ\leq T$.
\end{proof}

\begin{defi}
An ideal $P$ of $A$ is called prime if $P\neq A$ and, given $I$ and $J$ ideals of $A$,
\begin{displaymath}
IJ\leq P\Rightarrow I\leq P \textrm{ or } J\leq P.
\end{displaymath}
Also, $A$ is said to be  \textit{integral}, or an integral Green biset functor,  if the zero ideal is a prime ideal.
\end{defi}

The next, classical result, follows at once.

\begin{lema}
Let $I$ be an ideal of $A$. Then $A/I$ is an integral Green biset functor if and only if $I$ is prime.
\end{lema}

As a natural example of integral Green biset functors, we have the Green fields. Recall that a Green field is a simple commutative Green biset functor. Hence, in this case the zero ideal is clearly a prime ideal. We refer the reader to \cite{greenfields} for some properties of Green fields.

\begin{coro} 
\label{maxisprime}
Every maximal ideal of $A$ is prime.
\end{coro}
\begin{proof} The proof follows as in the classical case. If $I$ is an ideal of $A$, the ideals of the Green biset functor $A/I$ are the quotients $J/I$, where $J$ is an ideal of $A$ containing $I$. So, $I$ is maximal if and only if $A/I$ is a Green field.
\end{proof}

\begin{prop}
\label{equiv-prime}
An ideal $P$ of $A$ is prime if and only if it satisfies the following: Let $G$ and $H$ be finite groups and $a\in A(G)$ and $b\in A(H)$, then
\begin{displaymath}
a\times b\in P(G\times H)\Rightarrow a\in P(G) \textrm{ or } b\in P(H).
\end{displaymath}
\end{prop}
\begin{proof}
Suppose that $P$ is prime and that $a\times b\in P(G\times H)$. Let $I$ be the ideal generated by $a$, $J$ be the ideal generated by $b$ and $K$ be a finite group. By Remark \ref{desc-prod}, $t\in IJ(K)$ can be written as $t=\sum A(f)(m\times n)$, where the sum runs over some arrows $f:D\times D'\rightarrow K$ in  $R\mathcal{C}$, $m\in I(D)$ and $n\in J(D')$. Now, by Lemma \ref{sub-gen}, $m=A(\alpha)(a)$ and $n=A(\beta)(b)$ for some $\alpha:G\rightarrow D$ and $\beta:H\rightarrow D'$ in $\mathcal{P}_A$. Since $\alpha\in A(D\times G)$ and $\beta\in A(D'\times H)$, this translates as
\begin{displaymath}
A(\alpha)(a)=A(D\times\oviz{G})(\alpha\times a) \textrm{ and } A(\beta)(b)=A(D'\times\oviz{H})(\beta\times b).
\end{displaymath} 
Hence
\begin{displaymath}
 A(f)(m\times n)=A(f)\left((A(D\times\oviz{G})(\alpha\times a))\times (A(D'\times\oviz{H})(\beta\times b))\right),
\end{displaymath}
 which is equal to
\begin{displaymath}
A(f\circ (D\times\oviz{G}\times D'\times\oviz{H}))(\alpha\times a\times \beta \times b).
\end{displaymath} 
Since $A$ is commutative, this is equal to
\begin{displaymath}
A(f\circ (D\times\oviz{G}\times D'\times\oviz{H})\circ \Iso_{DGD'HGH}^{DGGD'HH})(\alpha\times \beta\times a \times b),
\end{displaymath} 
which is an element in $P(K)$. Hence,  $IJ\leq P$, so $I\leq P$ or $J\leq P$ and we obtain the result.

Now suppose that $P$ satisfies the property of the statement and let us see that it is a prime ideal. Suppose that $I$ and $J$ are ideals of $A$ such that $IJ\leq P$ and that $I\nleq P$. Let $G$ be a group such that $I(G)\nsubseteq P(G)$ and $a$ be an element in $I(G)$ not in $P(G)$. Then for any group $H$ and any $b\in J(H)$, we have
\begin{displaymath}
a\times b\in IJ(G\times H)\leq P(G\times H).
\end{displaymath}
Since $a\notin P(G)$, we must have $b\in P(H)$. Hence $J\leq P$.
\end{proof}

\begin{coro}
A is integral if and only if  given finite groups $G$ and $H$ and $a\in A(G)$, $b\in A(H)$, 
\begin{displaymath}
a\times b=0 \Rightarrow a=0 \textrm{ or } b=0.
\end{displaymath}
\end{coro}

\section{Prime ideals of $k B$}\label{primes in kB}

For the rest of the paper, we denote by $k$ a field of characteristic $0$. 

In this section, we give a characterization of the prime ideals of $kB$, and describe their poset, in terms of closed subsets of $[\Bgr]$.

\begin{prop}\label{product equals intersection}
Let $I$ and $J$ be ideals of $kB$. Let $\mathcal{A}_I=\Theta(I)$ and $\mathcal{A}_J=\Theta(J)$ denote the closed subsets corresponding respectively to $I$ and $J$ by Theorem~\ref{closed correspondence}. Then the closed subset $\CA_{IJ}=\Theta(IJ)$ corresponding to $IJ$ is $ \mathcal{A}_I\cap\mathcal{A}_J$. In particular $IJ=I\cap J$.
\end{prop}
\begin{proof}
By the definition of the product $IJ$, we have
$IJ(G)\subseteq I(G)\cap J(G)$ for every object $G$. It follows from Theorem \ref{closed correspondence} that $\mathcal{A}_{IJ}\subseteq\mathcal{A}_I\cap\mathcal{A}_J.$ Conversely, let $H\in\mathcal{A}_I\cap\mathcal{A}_J$. Then
$e_H^H\in I(H)$ and $e_H^H\in J(H)$. Hence
$ e_H^H\times e_H^H\in I(H)\times J(H).$
Since $\Iso^{\Delta(H)}_H\circ\Res^{H\times H}_{\Delta(H)}:H\times H\longrightarrow H,$ we obtain
\[
kB\!\left(\Iso^{\Delta(H)}_H\circ
\Res^{H\times H}_{\Delta(H)}\right)
(e_H^H\times e_H^H)
=
e_H^H\cdot e_H^H
=
e_H^H\in IJ(H).
\]
Therefore, $H\in\mathcal{A}_{IJ}.$ 
\end{proof}

\begin{defi} \label{prime subset}We say that an upper closed subset $\CA$ of $[\Bgr]$ is {\em prime} if the corresponding ideal $\Psi(\CA)=\sum_{H\in\mathcal{A}}\limits\mathbf{e}_H$ of Theorem~\ref{closed correspondence} is a prime ideal of $kB$.
\end{defi}

\begin{nota}
For $G\in [\Bgr]$, we set 
$$[G,\,.[=\{H\in [\Bgr]\mid G\ll H\}\textrm{ and }$$
$$\CP_G=\{X\in[\Bgr]\mid G\not\gg X\}.$$
If $\mathcal{A}$ is an upper closed subset of $[\Bgr]$, we set
\begin{displaymath}
\sur{\mathcal{A}}=[\Bgr]-\mathcal{A}.
\end{displaymath}
\end{nota}

\begin{rem}
\label{lower set}
Notice that if $\mathcal{A}$ is upper closed in $[\Bgr]$, then its complement $\sur{\mathcal{A}}$ is {\em lower} closed, that is: If $X \in\sur{\mathcal{A}}$ and $X\gg Y$
, then  $Y\in \sur{\mathcal{A}}$. Also, for $G\in [\Bgr]$, the sets  $[G,.\,[$ and $\CP_G$ are upper closed subsets of $[\Bgr]$ and
$$\sur{\CP_G}=\{X\in[\Bgr]\mid G\gg X\}.$$
\end{rem}

\begin{prop} \label{prime directed} Let $\mathcal{A}$ be a proper upper closed subset of $[\Bgr]$. The following conditions are equivalent:
\begin{enumerate}
\item $\CA$ is prime.
\item If $\mathcal{B}$ and $\mathcal{C}$ are upper closed subsets of $[\Bgr]$ such that $\mathcal{B}\cap\mathcal{C}\subseteq \mathcal{A}$, then $\mathcal{B}\subseteq \mathcal{A}$ or $\mathcal{C}\subseteq \mathcal{A}$.
\item $\sur{\CA}$ is a upper directed lower closed subset of $[\Bgr]$.
\end{enumerate}
\end{prop}
\begin{proof} \fbox{$1\Leftrightarrow 2$} This follows from Definition~\ref{prime subset} and Proposition~\ref{product equals intersection}. 
\mpn
\fbox{$2\Rightarrow 3$} Suppose that 2) holds. Let $G$ and $H$ be in $\sur{\CA}$ and consider the closed subsets $\CB=[G,\,.[$ and $\CC=[H,\,.[$ of $[\Bgr]$. Then $\CB\nsubseteq \CA$ as $G\in\CB-\CA$, and $\CC\nsubseteq \CA$ as $H\in\CC-\CA$. It follows that $\CB\cap\CC\nsubseteq \CA$, so there exists $K\in\CB\cap\CC\cap\sur{\CA}$. Equivalently $K\gg G$, $K\gg H$ and $K\in\sur{\CA}$. Then $K$ is an upper bound of $G$ and $H$ in $\sur{\CA}$, so $\sur{\CA}$ is upper directed, and 3) holds.\mpn
\fbox{$3\Rightarrow 2$} Suppose that $\sur{\CA}$ is upper directed and let $\mathcal{B}$ and $\mathcal{C}$ be closed subsets of $[\Bgr]$ with $\mathcal{B}\cap\mathcal{C}\subseteq \mathcal{A}$. Assume that $\mathcal{C}\nsubseteq \mathcal{A}$ and choose $H\in\mathcal{C}-\mathcal{A}$. If there exists $G\in\mathcal{B}-\mathcal{A}$, then $G$ and $H$ are in $\sur{\mathcal{A}}$, so there exists $X\in\sur{\mathcal{A}}$ such that $X\gg G$ and $X\gg H$. Then $X\in \mathcal{B}$, since $\mathcal{B}$ is closed, and $X\in\mathcal{C}$ since $\mathcal{C}$ is closed. It follows that $X\in\mathcal{B}\cap\mathcal{C}\subseteq \mathcal{A}$, which contradicts $X\in\sur{\mathcal{A}}$. Hence no such $G$ can exist, so $\mathcal{B}\subseteq \mathcal{A}$, and 2) holds.
\end{proof}
\begin{coro}\label{primer-ejem} Let $G\in[\Bgr]$. Then $\CP_G$ is prime.
\end{coro}
\begin{proof} The lower closed subset $\sur{\CP_G}=\{X\in[\Bgr]\mid G\gg X\}$ is upper directed, since it has a greatest element~$G$. Hence $\CP_G$ is prime, by Assertion 3 of Proposition~\ref{prime directed}.
\end{proof}

\begin{rem}
 From Section 7.2 in \cite{doublact} and Corollary \ref{maxisprime}, we know that $kB$ has a unique maximal ideal and that it is prime (see also Proposition 5.1.2 of \cite{biset} for the maximal ideals of $R B$, for a commutative unital ring $R$). This can  also be obtained from the previous corollary. Since the family $\CP_\uno$ is the greatest proper closed subset of $[\Bgr]$, its associated ideal is the unique maximal ideal of $kB$. Hence, by the corollary, it is prime. 
\end{rem}

\begin{teo} \label{primes and directed}Let $\CU$ be the set of  non-empty upper directed lower closed subsets of $[\Bgr]$, ordered by inclusion. Let $\CX$ be the set of prime upper closed subsets of $[\Bgr]$, ordered by inclusion. Then the maps
$$\Xi:\CS\in \CU \mapsto\bigcap_{G\in \CS}\CP_G$$
and
$$\Phi:\CP\in \CX \mapsto \sur{\CP}=[\Bgr]-\CP$$
are well defined anti-isomorphisms of posets $\CU\to \CX$ and $\CX\to \CU$ (respectively), inverse to each other.
\end{teo}
\begin{proof} 
First, the map $\Phi$ is well defined, since if $\CP\in\CX$, then $\sur{\CP}\in\CU$, by Proposition~\ref{prime directed}. Also,  it is clear that $\Phi$ is an inclusion reversing map. To prove that $\Xi$ is well defined, we must check that if $\mathcal{S}$ is a  non-empty upper directed lower closed subset of $[\Bgr]$, then $\bigcap_{G\in \CS}\limits\CP_G$ is a prime upper closed subset of $[\Bgr]$. This set is clearly an upper closed subset, since every $\CP_G$ is, and it is a proper subset of $[\Bgr]$, since $\mathcal{S}$ is non-empty. So we must prove that the set $\CT=\sur{\bigcap_{G\in \CS}\limits\CP_G}=\bigcup_{G\in \CS}\limits\sur{\CP_G}$ is directed. But if $G$ and $H$ are in $\CT$, then there exist $X$ and $Y$ in $\CS$ such that $G\in \sur{\CP_X}$ and $H\in \sur{\CP_Y}$, that is $X\gg G$ and $Y\gg H$. Now since $\CS$ is directed, there exist $K\in \CS$ with $K\gg X$ and $K\gg Y$. Hence $K\gg G$ and $K\gg H$, and $K\in\CT$ since $K\in\CS$ and $K\in \sur{\CP_K}$. Thus $K$ is an upper bound for $G$ and $H$ in $\CT$. Hence $\CT$ is directed, as was to be shown. So the map $\Xi$ is also well defined, and it is clearly an inclusion reversing map.\par
Now let $\CS\in\CU$. Then $(\Phi\circ\Xi)(\CS)=\sur{\bigcap_{G\in \CS}\limits\CP_G}=\bigcup_{G\in \CS}\limits\sur{\CP_G}$. If $G\in \CS$, then since $G\in\sur{\CP_G}$, we have also $G\in \bigcup_{G\in \CS}\limits\sur{\CP_G}$. Hence $\CS\subseteq (\Phi\circ\Xi)(\CS)$. \par
Conversely, if $H\in (\Phi\circ\Xi)(\CS)=\bigcup_{G\in \CS}\limits\sur{\CP_G}$, then there exists $G\in \CS$ such that $H\in\sur{\CP_G}$. Then $G\gg H$, so $H\in\CS$ since $G\in \CS$ and $\CS$ is lower closed. It follows that $\Phi\circ \Xi$ is the identity map of $\CU$.\par
Now let $\CP\in \CX$. Then $(\Xi\circ\Phi)(\CP)=\bigcap_{G\in \sur{\CP}}\limits\CP_G$. If $L\in \sur{\CP}$, then $L\notin \bigcap_{G\in \sur{\CP}}\limits\CP_G$, since $L\notin \CP_L$. Hence $\sur{\CP}\subseteq \sur{\bigcap_{G\in \sur{\CP}}\limits\CP_G}$, that is, $\bigcap_{G\in \sur{\CP}}\limits\CP_G\subseteq \CP$. \par
Conversely, let $H\in \CP$ be such that $H\notin \bigcap_{G\in \sur{\CP}}\limits\CP_G$. Then there exists $G\in\sur{\CP}$ such that $H\in\sur{\CP_G}$. Then $G\gg H$, so $H\in \sur{\CP}$ since $G\in\sur{\CP}$ and $\sur{\CP}$ is lower closed. This contradicts our assumption that $H\in\CP$. It follows that $\bigcap_{G\in \sur{\CP}}\limits\CP_G= \CP$. In other words $\Xi\circ\Phi$ is the identity map of $\CX$, which completes the proof.
\end{proof} 
\begin{coro} The poset of prime ideals of $kB$ (ordered by inclusion)  is anti-isomor\-phic to the poset of  non-empty upper directed lower closed subsets of $([\Bgr],\gg)$.
\end{coro}
\begin{proof} This follows from Theorem~\ref{primes and directed} and Theorem~\ref{closed correspondence}.
\end{proof}

\section{Directed subsets and saturating subgroups}\label{saturating}

In this section, we state some properties of products of ideals of $kB$ and directed subsets of $[\Bgr]$, in terms of subgroups of direct products.\par
For finite groups $G$ and $H$, we say that a subgroup $L$ of $G\times H$ is {\em saturating} (see Section 9.1 of ~\cite{doublact}) if the projection of $L$ on $G$ is the whole of $G$ and the projection of $L$ on $H$ is the whole of~$H$.  We denote by $\Sigma_{G,H}$ the set of saturating subgroups of $G\times H$, and by $[\Sigma_{G,H}]$ a set of representatives of $(G\times H)$-conjugacy classes in $\Sigma_{G,H}$. Note that $(G\times H)\in\Sigma_{G,H}$, so $\Sigma_{G,H}$ is non-empty.\par

Saturating subgroups play a role in products of ideals of $kB$:

\begin{lema} \label{eGG times eHH}Let $G$ and $H$ be finite groups. Then in $\Q B(G\times H)$, we have
$$e_G^G\times e_H^H=\sum_{L\in [\Sigma_{G,H}]}e_L^{G\times H}.$$
\end{lema}
\begin{proof} Let $M=(\un\times H)\normal (G\times H)$. Then $(G\times H)/M\cong G$. By Theorem 5.2.4 of \cite{biset}, we have
$$\Inf_{G}^{G\times H}e_G^G=\sum_{\substack{X\leq G\times H\\XM=_{G\times H}(G\times H)\\X {\mathrm{mod.}} (G\times H)}}e_X^{G\times H}.$$
Now $XM=_{G\times H}(G\times H)$ if and only if $XM=(G\times H)$. This in turn is equivalent to saying that the first projection $p_1(X)$ is equal to $G$. Thus
$$\Inf_{G}^{G\times H}e_G^G=\sum_{\substack{X\leq G\times H\\p_1(X)=G\\X {\mathrm{mod.}} (G\times H)}}e_X^{G\times H}.$$
Similarly, we get 
$$\Inf_{H}^{G\times H}e_H^H=\sum_{\substack{Y\leq G\times H\\p_2(Y)=H\\Y {\mathrm{mod.}} (G\times H)}}e_Y^{G\times H}.$$
Now $e_G^G\times e_H^H=\big(\Inf_{G}^{G\times H}e_G^G\big)\cdot\big(\Inf_{H}^{G\times H}e_H^H\big)$, so
\begin{align*}
e_G^G\times e_H^H&=\sum_{\substack{X\leq G\times H\\p_1(X)=G\\X {\mathrm{mod.}} (G\times H)}}\sum_{\substack{Y\leq G\times H\\p_2(Y)=H\\Y {\mathrm{mod.}} (G\times H)}}(e_X^{G\times H}\cdot e_Y^{G\times H})\\
&=\sum_{\substack{X\leq G\times H\\p_1(X)=G\\p_2(X)=H\\X {\mathrm{mod.}} (G\times H)}}e_X^{G\times H},
\end{align*}
since $e_X^{G\times H}\cdot e_Y^{G\times H}=0$ unless $X$ and $Y$ are conjugate in $(G\times H)$. In other words
$$e_G^G\times e_H^H=\sum_{L\in [\Sigma_{G,H}]}e_L^{G\times H},$$
as was to be shown.
\end{proof}
\begin{coro} Let $G$ and $H$ be $B$-groups. Then the product of the ideals $\mathbf{e}_G$ and $\mathbf{e}_H$ of $kB$ is equal to
$$\mathbf{e}_G \mathbf{e}_H=\sum_{L\in [\Sigma_{G,H}]}\mathbf{e}_L=\sum_{L\in [\Sigma_{G,H}]}\mathbf{e}_{\beta(L)}.$$
\end{coro}
\begin{proof} This is almost straightforward  from Lemma~\ref{eGG times eHH}: It is easy to see that the ideal $\mathbf{e}_G \mathbf{e}_H$ is generated by $e_G^G\times e_H^H=\sum_{L\in[\Sigma_{G,H}]}\limits e_L^{G\times H}$, so $\mathbf{e}_G \mathbf{e}_H$ is the sum of the ideals generated by $e_L^{G\times H}$, for $L\in [\Sigma_{G,H}]$. Moreover, the ideal of $kB$ generated by $e_L^{G\times H}$ is equal to $\mathbf{e}_L$, since $e_L^{G\times H}$ is a scalar multiple of $\Ind_L^{G\times H}e_L^L$, and $e_L^L$ is a non-zero scalar multiple of $\Res_L^{G\times H}e_L^{G\times H}$. Finally $\mathbf{e}_L=\mathbf{e}_{\beta(L)}$ for any finite group $L$, by Proposition~5.4.10 of~\cite{biset}.
\end{proof}

\begin{coro} The Green biset functor $kB$ is integral.
\end{coro}
\begin{proof} Indeed, if $I$ and $J$ are non-zero ideals of $kB$, then there exist finite groups $G$ and $H$ such that $e_G^G\in I(G)$ and $e_H^H\in J(H)$. By Lemma~\ref{eGG times eHH}, the product $e_G^G\times e_H^H$ is non-zero, so $IJ$ is non-zero.
\end{proof}
Saturating subgroups of products also help finding possible upper bounds of $B$-groups in the poset $([\Bgr],\gg)$:

\begin{lema} \label{saturating B-group}Let $G$ and $H$ be $B$-groups. Let $X$ be a finite group such that $X\gg G$ and $X\gg H$. Let $Y$ be a quotient of $X$ such that $Y\gg G$ and $Y\gg H$, and assume that $Y$ is minimal (for the relation $\gg$) with these properties. Then:
\begin{enumerate}
\item $Y$ is a $B$-group.
\item Let $s:Y\twoheadrightarrow G$ and $t:Y\twoheadrightarrow H$ be surjective group homomorphisms. Then $\Ker(s)\cap \Ker(t)=\un$, so $Y$ is isomorphic to the saturating subgroup $(s\times t)(Y)$ of $G\times H$.
\end{enumerate}
\end{lema}
\begin{proof} 1. Since $G$ and $H$ are quotient $B$-groups of $Y$, they are quotients of $\beta(Y)$, and $Y\gg\beta(Y)$. By minimality of $Y$, we have $\beta(Y)\cong Y$, that is, $Y$ is a $B$-group. \medskip\par\noindent
2. Let $s:Y\twoheadrightarrow G$ and $t:Y\twoheadrightarrow H$ be surjective group homomorphisms. Then $(s\times t)(Y)$ is a saturating subgroup of $G\times H$, so $(s\times t)(Y)\gg G$ and $(s\times t)(Y)\gg H$. By minimality of $Y$, we get that $Y\cong (s\times t)(Y)$, so $\Ker(s)\cap \Ker(t)=\un$, and $Y$ is isomorphic to the saturating subgroup $(s\times t)(Y)$ of $G\times H$.
\end{proof}

\begin{coro} Let $\CS$ be a lower closed subset of $[\Bgr]$. The following conditions are equivalent:
\begin{enumerate}
\item The set $\CS$ is upper directed.
\item For any $G$ and $H$ in $\CS$, there exists a saturating subgroup $K$ of $G\times H$, which is a $B$-group, and such that $[K]\in\CS$.
\end{enumerate}
\end{coro}

{\bf \noindent Examples:}

\begin{enumerate}
\item Let $\mathcal{A}$ be a closed subset of $[\Bgr]$, and assume that $\sur{\mathcal{A}}$ is ``weakly multiplicative'', that is
$$G,H\in\sur{\mathcal{A}} \Rightarrow[\beta(G\times H)]\in\ \sur{\mathcal{A}}.$$
If $\sur{\mathcal{A}}$ is weakly multiplicative, then it is directed: Indeed, if $G$ and $H$ are in $\sur{\mathcal{A}}$, then $L:=[\beta(G\times H)]$ is in $\sur{\mathcal{A}}$, and it maps surjectively to $G$ and to~$H$. Hence $\CA$ is prime.
The converse, nevertheless, is not true. There exists a closed subset $\CA$ of $[\Bgr]$ such that $\sur{\CA}$ is a directed set, but it is not weakly multiplicative.  The following example (which follows from GAP calculations - \cite{GAP4}) provides such a set. 

In what follows, for an integer $n\geq 3$, we denote by $D_{2n}$ the dihedral group of order $2n$. Let $K=D_{12}$ and $\CA=\CP_K$. Then, $K$ is a $B$-group and, by Corollary~\ref{primer-ejem}, $\sur{\CA}=\sur{\CP_K}$ is directed. Now, $K$ admits a quotient $B$-group isomorphic to the symmetric group $S_3$. Hence, $K$ and $S_3$ are quotients of $K$, but $\beta(K\times S_3)$, isomorphic to $S_3\times S_3$, is not. That is $K$ and $S_3$ are in $\sur{\CA}$, whereas $\beta(K\times S_3)\notin \sur{\CA}$.

\item As an example of weakly multiplicative subset, let $\mathcal{A}$ be the subset of $[\Bgr]$ consisting of {\em non-nilpotent groups}\footnote{Recall from \cite{doublact} that a $B$-group $G$ is nilpotent if and only if $G$ is isomorphic to $(\Z/n\Z)^2$, where $n$ is a squarefree integer.}. Then clearly, if $G$ and $H$ are nilpotent $B$-groups, then $\beta(G\times H)$ is also nilpotent.
\item More generally, fix a class $\mathcal{P}$ of finite groups, which is closed under quotients and direct products. Let $\sur{\mathcal{A}}=[\Bgr]\cap \mathcal{P}$. Then $\mathcal{A}$ is closed, and $\sur{\mathcal{A}}$ is weakly multiplicative. So $\CA$ is prime.
\item The next example also follows from GAP calculations. It shows that in general, for two $B$-groups $G$ and $H$, there is no least upper bound for the pair $\{G,H\}$ in the poset $([\Bgr],\gg)$.\par
Let $G=S_3$ and $H=D_{20}$. Then the saturating subgroups of $G\times H$ which are $B$-groups are conjugate to $K$ or $L$, where
\begin{itemize}
\item $K$ is isomorphic to $D_{60}$,
\item $L$ is isomorphic to the direct product $S_3\times D_{10}$, which is the group $\beta(G\times H)$.
\end{itemize}
Then $K$ and $L$ are non-isomorphic $B$-groups of the same order, so none of them is a quotient of the other. This shows that $G$ and $H$ have no least upper bound in the poset $([\Bgr],\gg)$.
\end{enumerate}

\section{The Zariski topology on $\operatorname{Spec}(kB)$}\label{zariski}

\begin{nota}
If $X$ is a set, its power set will be denoted by $\mathbb{P}(X)$.
\end{nota}

\begin{defi}
The prime spectrum of $kB$ is the set
$$
\operatorname{Spec}(kB)
=
\{P\lneq kB\mid P\text{ is a prime ideal of }kB\}.
$$
For each ideal $I$ of $kB$, define
$$
V(I)
=
\{P\in\operatorname{Spec}(kB)\mid I\leq P\}.
$$
As in the classical case, these satisfy $V(0)=\operatorname{Spec}(kB)$, $V(kB)=\emptyset$,
$$
\bigcap_{\lambda\in\Lambda}V(I_\lambda)
=
V\left(\sum_{\lambda\in\Lambda}I_\lambda\right),
$$
for a set $\Lambda$, and
$$
V(I)\cup V(J)=V(IJ).
$$
The \emph{Zariski topology} on $\operatorname{Spec}(kB)$ is the topology having as closed sets the sets $V(I)$.
\end{defi}

\begin{rem}
Theorem \ref{closed correspondence} implies, in particular, that $\operatorname{Spec}(kB)$ is a set. But this is true for any commutative Green biset functor $A$. Indeed, the ideals of $A$ are completely determined by the set $\bigcup_G\mathbb{P}\big(A(G)\big)$, with $G$ running through a set of representatives of the isomorphism classes of finite groups.
Thus, $\operatorname{Spec}(A)$ is a set and the Zariski topology on it can be defined as above.
\end{rem}

\begin{rem}
Let $G$ be a finite group and $\Theta$ be as in Theorem~\ref{closed correspondence}.

 Since 
 $\Theta(\mathbf e_G)=[G,\,.[$, we have
\begin{displaymath}
\begin{array}{rcl}
V(\mathbf e_G)&=&
\{P\in\operatorname{Spec}(kB)\mid
[G,\,.[\subseteq\Theta(P)\}\\
&=&\{P\in\operatorname{Spec}(kB)\mid G\in\Theta(P)\}.
\end{array}
\end{displaymath}
The last equality follows from the fact that $\Theta(P)$ is upper closed.
\end{rem}

\begin{prop}
Let $\mathcal{X}$ be the set of prime upper closed subsets of $[\Bgr]$. The correspondence $\Theta$ of Theorem~\ref{closed correspondence} induces a topology in $\mathcal{X}$, for which the collection of closed sets is given by 
$$
\mathcal V(\mathcal A)
=
\{\mathcal P\in \mathcal{X}\mid \mathcal A\subseteq\mathcal P\},
$$
for $\mathcal A$ an upper closed subset  of $[\Bgr]$. With this topology, $\mathcal{X}$ is homeomorphic to $\operatorname{Spec}(kB)$ with the Zariski topology.
\end{prop}
\begin{proof}
The correspondence $\Theta$ naturally induces a bijection of lattices from the power set of the set of ideals of $kB$ to the power set of upper closed subsets of $[\Bgr]$. Hence, by the definition of $\mathcal{X}$,  $\Theta$ induces a bijection of lattices from $\mathbb{P}(\operatorname{Spec}(kB))$ to $\mathbb{P}(\mathcal{X})$. 
In particular, $\mathcal{X}$ inherits a topology from $\operatorname{Spec}(kB)$ with which it is homeomorphic to it.
Finally, we clearly have
\begin{displaymath}
\Theta (V(I))=\mathcal{V}(\Theta (I)),
\end{displaymath}
for $I$ an ideal of $kB$.
\end{proof}

\begin{teo}\label{irreducible}
The space $\operatorname{Spec}(kB)$ is irreducible.
\end{teo}
\begin{proof}
 Let $J$ be the unique maximal ideal of $kB$ and $V(I)$ be a nonempty closed subset of $\operatorname{Spec}(kB)$.
Then $I$ is proper, so $I\subseteq J$. Since $J$ is prime, we have $J\in V(I)$.
Thus, every nonempty closed subset contains $J$ and, consequently,
any two nonempty closed subsets intersect. Therefore $\operatorname{Spec}(kB)$ is irreducible.
\end{proof}

It would be interesting to study the Zariski topology on the prime spectra of other commutative Green biset functors and determine which of the properties established here extend beyond the Burnside functor.

\bibliographystyle{abbrv}
\bibliography{prime-ideals-KB}

\begin{thebibliography}{10}

\bibitem{doublact}
S.~Bouc.
\newblock Foncteurs d'ensembles munis d'une double action.
\newblock {\em J. Algebra}, 183(0238):664--736, 1996.

\bibitem{biset}
S.~Bouc.
\newblock {\em Biset functors for finite groups}, volume 1990 of {\em Lecture
  Notes in Mathematics}.
\newblock Springer-Verlag, Berlin, 2010.

\bibitem{centros}
S.~Bouc and N.~Romero.
\newblock The center of a {G}reen biset functor.
\newblock {\em Pacific J. Math.}, 303(2):459--490, 2019.

\bibitem{greenfields}
S.~Bouc and N.~Romero.
\newblock Green fields.
\newblock {\em Expo. Math.}, 40(2):341--356, 2022.

\bibitem{shifted}
S.~Bouc and N.~Romero.
\newblock Shifted functors of linear representations are semisimple.
\newblock {\em Math. Z.}, 300:247--257, 2022.

\bibitem{koszul-monoidal}
S.~Bouc and N.~Romero.
\newblock Koszul complex for linear monoidal functors.
\newblock {\em Bol. Soc. Mat. Mex.}, 32:68, 2026.

\bibitem{separability}
S.~Bouc and N.~Romero.
\newblock On the separability of some {G}reen biset functors.
\newblock Preprint {\tt arXiv:2604.07627}, 2026.

\bibitem{calderon-ideals}
M.~Calder\'{o}n.
\newblock Ideals of some {G}reen biset functors.
\newblock {\em J. Pure. Appl. Algebra}, 229:108117, 2025.

\bibitem{coskun-muslumov}
O.~Co\c{s}kun and R.~Muslumov.
\newblock Simple functors over the {G}reen biset functor of section {B}urnside
  rings.
\newblock {\em Comm. Algebra}, 52:668--694, 2024.

\bibitem{GAP4}
The GAP~Group.
\newblock {\em {GAP -- Groups, Algorithms, and Programming, Version 4.16.1}},
  2026.
\newblock \verb+(http://www.gap-system.org)+.

\bibitem{garcia-support}
B.~Garc\'{\i}a.
\newblock Essential support of {G}reen biset functors via morphisms.
\newblock {\em Arch. Math. (Basel)}, 116:23--32, 2021.

\bibitem{romero-simple}
N.~Romero.
\newblock Simple modules over {G}reen biset functors.
\newblock {\em J. Algebra}, 367:203--221, 2012.

\bibitem{romero-hochschild}
N.~Romero.
\newblock Hochschild cohomology for functors on linear symmetric monoidal
  categories.
\newblock {\em Ann. K-Theory}, 9(3):475--497, 2024.

\end{thebibliography}

\centerline{\rule{5ex}{.1ex}}
\begin{flushleft}
Serge Bouc, CNRS-LAMFA, Universit\'e de Picardie, 33 rue St Leu, 80039, Amiens, France.\\
{\tt serge.bouc@u-picardie.fr}\vspace{1ex}\\
J. Miguel Calderón, CIMAT-Mérida, 
Carretera Sierra Papacal--Chuburná Puerto Km. 5.5,
Sierra Papacal, 97302, Mérida, Yucatán, Mexico.\\
{\tt calderonl@cimat.mx} \vspace{1ex}\\
Nadia Romero, DEMAT, UGTO, Jalisco s/n, Mineral de Valenciana, 36240, Guanajuato, Gto., Mexico.\\
{\tt nadia.romero@ugto.mx}\vspace{1ex}\\
\end{flushleft}

\end{document}